\documentclass[12pt,a4paper]{amsart}

\usepackage{amsmath}
\usepackage{amssymb}
\usepackage{fullpage}
\usepackage[shortlabels]{enumitem}

\usepackage[textwidth=2.1cm, textsize=tiny]{todonotes}
\makeatletter%
\@mparswitchfalse%
\makeatother%
\normalmarginpar

\newcommand\restr[2]{\ensuremath{#1\bigr|}_{#2}}

\theoremstyle{plain}
\newtheorem{theorem}{Theorem}[section]   
\newtheorem{fact}[theorem]{Fact}
\newtheorem{corollary}[theorem]{Corollary}     
\newtheorem{lemma}[theorem]{Lemma}         
\newtheorem{proposition}[theorem]{Proposition}  
\theoremstyle{definition}
\newtheorem{definition}[theorem]{Definition}   
\theoremstyle{remark}
\newtheorem{remark}[theorem]{Remark}        

\numberwithin{equation}{section}

\newcommand{\ep}{\varepsilon}

\newcommand{\vf}{\varphi}
\newcommand{\interior}{\operatorname{int}}

\newcommand{\dist}{\operatorname{dist}}

\newcommand{\Tan}{\operatorname{Tan}}
\newcommand{\Sp}{\rm Sp}
\newcommand{\Nor}{{\rm Nor}\,}
\newcommand{\dimtop}{\operatorname{dim}_{\mathrm{top}}}%

\newcommand{\setsep}{\colon\,}
\newcommand{\eqdef}{\mathrel{\mathop:}=}%
\newcommand{\Eqdef}{=\mathrel{\mathop:}}%

\newcommand{\eps}{\varepsilon}%
\let\phi\varphi%
\let\leq\leqslant%
\let\geq\geqslant%
\let\tilde\widetilde%

\newcommand{\N}{\mathbb{N}}%
\newcommand{\R}{\mathbb{R}}%
\newcommand{\Ve}{{\mathcal{V}}}
\newcommand{\Z}{{\mathcal{Z}}}

\newcommand{\HH}{\mathcal{H}}%

\newcommand{\norm}[1]{\left\lVert#1\right\rVert}%
\newcommand{\abs}[1]{\left\lvert#1\right\rvert}%

\newcommand{\Id}{\operatorname{Id}}
\newcommand{\lspan}{\operatorname{span}}%
\newcommand{\Unp}{\operatorname{Unp}}%

\usepackage[final,colorlinks]{hyperref}

\begin{document}

\title[Some remarks on prox-regular sets]{Some remarks on prox-regular sets in Hilbert spaces}

\date{\today}

\author{Martin Rmoutil}
\author{Lud\v ek Zaj\'\i\v cek}
\address{Charles University, Faculty of Mathematics and Physics, Sokolovsk\'a~83, 186~75 Praha~8, Czech Republic.}
\email{rmoutil@karlin.mff.cuni.cz, zajicek@karlin.mff.cuni.cz}

\begin{abstract}
Uniformly prox-regular sets in Hilbert spaces naturally generalize Federer's sets with positive reach defined in Euclidean spaces. We show how several (essentially) well-known results on sets with positive reach can be nontrivially generalized to (uniformly) prox-regular sets in Hilbert spaces. For example, we show that the topological and Hausdorff dimensions are equal for uniformly prox-regular sets in separable Hilbert spaces.  We prove also a result on local behaviour of prox-regular sets, which is new also for sets with positive reach.
\end{abstract}

\maketitle

{\it Keywords}:  prox-regular set, uniformly prox-regular set, Hilbert space, positive reach
\bigskip

{\it 2020 Mathematics Subject Classification}: Primary: 52A30; secondary: 46B99

\section{Introduction}

H.~Federer (1959) in his deep paper~\cite{F} defined, studied and applied {\it sets of positive reach}  in $\R^d$. A closed set $A \subset \R^n$ has positive reach if:
\begin{equation}\label{E:defPR}
  \text{$P_A$ is single-valued on $U_r(A)$ for some  $r>0$,}\tag{PR}
\end{equation}
where $P_A$ denotes the (multivalued) metric projection on $A$, and $U_r(A)$ denotes the open $r$-neighbourhood of~$A$. In~$\R^d$, property~\eqref{E:defPR} is known (cf. e.g.~\cite[Theorem~4.8~(4)]{F}) to be equivalent to the following ``formally stronger'' condition:
\begin{equation}\label{E:defPR*}
  \text{$P_A$ is {\it single-valued and continuous} on $U_r(A)$ for some  $r>0$.}\tag{PR*}
\end{equation}
It is not known whether these two properties coincide in Hilbert spaces.

Sets with property~\eqref{E:defPR*} in a Hilbert space $X$ retain many nice properties of sets with positive reach, so they provide a ``right'' generalization of the latter sets. These sets in $X$ coincide with   {\it uniformly prox-regular} sets from~\cite{PRT} (and also with  proximally smooth sets from~\cite{CSW}). Some authors require sets of positive reach, uniformly prox-regular sets etc. to be nonempty, but for technical reasons we admit empty sets as well.

We will show how several further (essentially well-known) results on sets with positive reach can be generalized to results on uniformly prox-regular sets in Hilbert spaces. Our proofs are different than in the finite-dimensional case, they are based on results found in~\cite{Th2}.

In Section~\ref{ulpr} we prove (see Theorem~\ref{prskou}) that if a subset $A$ of a Hilbert space is prox-regular at a point $a \in A$, then the intersection of $A$ with some closed ball centered at $a$  is uniformly prox-regular.
In Euclidean spaces, this fact is well known; it can be easily deduced from~\cite[Lemma~4.3]{Rat} (cf.~\cite[Lemma~3.4~(i)]{RZ1}), but also from~\cite[Theorem~4.10~(5)]{F} (cf.~\cite[Lemma~2.16]{RZ2}). However, to our best knowledge, this result is new in Hilbert spaces.

Further, we prove that the intersection of uniformly prox-regular sets $A$ and $B$ in a Hilbert space is uniformly prox-regular, whenever their union is uniformly prox-regular. In Euclidean spaces, this fact is proved in~\cite[Theorem~5.16]{F}. We observe also  that if $A$ and $B$ are as above and $\dist(A\setminus B, B\setminus A)>0$, then $A\cup B$ (and so also $A \cap B$) is uniformly prox-regular. This observation and its natural generalization (for the union of a system of sets) are almost trivial in finite-dimensional spaces, but possibly    new.

In Section~\ref{tdim} we prove some results about uniformly prox-regular sets in separable  Hilbert spaces. They essentially generalize \cite[Remark~4.15~(2)]{F} whose proof is sketched only (cf.~Remark~\ref{federer} below).

In particular, we prove that if $A$ is a nonempty uniformly prox-regular subset of a separable Hilbert space $X$, then
\begin{equation}\label{dims}
\dimtop A = \dim_H A = \sup \bigr\{\dim(\Tan(A,x))\setsep x \in A \bigl\}.
\end{equation}

For sets $A \subset \R^d$ this fact can be found in the literature (see~\cite[(3.2)]{RZ1} and~\cite[p.~932]{Ly}) where it is based on the (not completely proved) first part of~\cite[Remark 4.15~(2)]{F}. Its validity follows from our Theorem~\ref{T:function} (see Remark~\ref{dimca}), which (together with its consequences) is new and interesting also in the finite-dimensional case; however, in our opinion, Federer essentially obtained these results without explicitly stating them (cf. Remark~\ref{aprplocha}).

\section{Preliminaries}

\subsection{Basic notation}
The norm and the scalar product in any  (real) Hilbert space $X$ are denoted by $|\cdot|$ and $\langle\cdot,\cdot \rangle$. If $A\subset E \subset X$, we denote by $\overline A$,  $\interior A$, and $\partial A$ (resp. $\overline A_E$,  $\interior_E A$, and $\partial_E A$) the closure, the interior, and the boundary of $A$ in $X$ (resp. in $E$). The linear span of a set $A \subset X$ is denoted by $\lspan A$.
If $f\colon M \to \R^d$ and $g\colon M \to \R^d$, we set  $\norm{f-g}_{\infty}\eqdef \sup_{x\in M} \abs{f(x)-g(x)}$.
The open and closed balls centered at $c \in X$ with radius $r>0$ are denoted by $B(c,r)$ and $\overline B(c,r)$.
For $A \subset X$, we define also  the distance function $d_A(x)= \dist(x,A) \eqdef \inf\{|x-a|\setsep a \in A\},\  x \in X$, and the open $r$-neighbourhood of $A$ as $U_r(A)\eqdef \{x\in X\setsep d_A(x) < r\}$. Further, we define the (multivalued) metric projection
\[P_A(x) = \{a \in A\setsep |x-a|= d_A(x)\},\quad x \in X,\]
the set $\Unp(A)\eqdef \{x\in X\setsep P_A(x)\text{ is a singleton}\}$, and the corresponding single-valued projection $p_A\colon \Unp(A)\to A$  by the formula $P_A(x)= \{p_A(x)\},\ x \in \Unp(A)$.
Note that if $A\subset X$ is a closed affine space, then $p_A$ is defined on all $X$ and is equal to the orthogonal projection to $A$.
If $X$ is a separable metric space, $\dimtop X$ will denote the topological dimension, which is defined (and called dimension, $\dim X$) in~\cite{HW}.
By $\dim_H X$ we denote the Hausdorff dimension of $X$. For all separable metric spaces $X$ we have (see~\cite[p.~107]{HW})  that
\begin{equation}\label{thdim}
\dim_H X \geq \dimtop X.
\end{equation}

\subsection{Some facts about the metric on the set of all closed vector subspaces}

For~each nonzero Hilbert space $X$ we denote by $\Sp(X)$ the set of all nonzero closed vector subspaces of $X$ and, for $k\in \N$, by $\Sp_k(X)$ the set of all $k$-dimensional $U\in \Sp(X)$.
For $U, V \in  \Sp(X) $ we set
\[  \theta(U,V) = \max\left( \sup_{u \in U\cap S_X} \dist(u,V), \sup_{v \in V \cap S_X} \dist(v,U)\right),\]
where $S_X$ is the unit sphere of $X$. Then $\theta$ is a metric on $\Sp(X)$ (see e.g.~\cite[pp.~8,9]{Be}).
We will need the following well-known properties of $\theta$.

\begin{fact}\label{theta}
Let $X$ be a nonzero separable Hilbert space. Then we have:
\begin{enumerate}[(i)]
\item
For each $k \in \N$, the  metric space $(\Sp_k(X),\theta)$ is  separable.
\item
Let $Z\in \Sp(X)$ be a topological complement of $Y\in \Sp(X)$. Then there exists $\ep>0$ such that
 $Z\in \Sp(X)$ is a topological complement of each  $Y'\in \Sp(X)$ with $\theta(Y,Y')< \ep$.
\end{enumerate}
\end{fact}
\begin{proof}
Statement (i) follows from~\cite[Proposition~2.253~(i)]{Th2} and~\cite[(2.91),~p.~216]{Th2}.
Statement (ii) follows e.g. from~\cite[Theorem~5.2]{Be}.
\end{proof}

\subsection{Some facts on prox-regularity}

In this subsection, $X$ is always a real Hilbert space and $A\subset X$.

A~set $A$ is {\it $r$-prox-regular} ($0<r<\infty$) if and only if (the single-valued projection) $p_A$ is well defined and continuous on $U_r(A)$ (see~\cite[Theorem~15.28, $(a)\Leftrightarrow (m)$]{Th2}). So~$A$ is uniformly prox-regular if and only if it is $r$-prox-regular for some $r$.

Further, if $A$ is closed and $a\in A$ then $A$ is {\it prox-regular at $a$} if and only if there exists a neighbourhood $U$ of $a$ such that $p_A$ is well defined and continuous on $U$ (see~\cite[Theorem~15.73, $(a)\Leftrightarrow (j)$]{Th2}). We say (cf.~\cite[Definition~1]{CT}) that a closed set $A$ is prox-regular if it is prox-regular at each of its points.

Following notation from~\cite{F}, for {\it each} $A\subset X$ and $a\in A$ we define $\Tan(A,a)$ as the set of all $u\in X$ such that either $u=0$ or there exist $a\neq a_i\in A$ and $r_i>0$ such that $a_i\to a$ and $r_i(a_i-a)\to u$, $i\to\infty$. So $\Tan(A,a)$ is the classical Bouligand tangent cone (denoted $T^B(A;a)$  in~\cite{Th1},~\cite{Th2}).

If $A$ is prox-regular at $a$ then $\Tan(A,a)$ coincides with the Clarke tangent cone (denoted $T^C(A;a)$ in~\cite{Th1},~\cite{Th2}, see~\cite[Proposition~15.75~(b)]{Th2}) and consequently  $\Tan(A,a)$ is a closed {\it convex} cone. Moreover, for the same reason,
\begin{equation}\label{limd}
\lim_{t\to 0+}  \frac{\dist(a+th,A)}{t}=0\quad \text{whenever}\quad h \in \Tan(A,a).
\end{equation}
This fact follows immediately from the formula for the Clarke tangent cone in~\cite[p.~199]{CG} (which is an easy reformulation of the description of $T^C(A;a)$ in~\cite[p.~65]{Th1}).

The normal cone of $A\subset X$ at $a\in A$ is defined as the dual cone
\begin{equation}   \label{norcone}
  \Nor(A,a)\eqdef \{u\in X\setsep \langle u,v\rangle \leq 0\text{ for any }v\in\Tan(A,a)\}.
\end{equation}

If $A$ is prox-regular at $a$ then \cite[Proposition~15.75~(b)]{Th2} implies that
\begin{equation}\label{rovnor}
\Nor(A,a) =  N^C(A;a) = N^P(A;a),
\end{equation}
where $N^C(A;a)$ and $N^P(A;a)$ are the Clarke and  proximal normal cones.

We will also need the following

\begin{fact}\label{zaklvl}
Let $A$ be an $r$-prox-regular set in a Hilbert space $X$. Then the following assertions hold:
\begin{enumerate}[(i)]
\item
If $0<s< r$, then $p_A$ is Lipschitz on $U_s(A)$.
\item
If $a\in A$, $v \in \Nor (A,a)$, $|v|=1$ and $0<t<r$, then $p_A(a+tv)= a$.
\item
$\dist(b-a,\Tan(A,a)) \leq |b-a|^2/(2r)$\ whenever\ \ $a,b \in A$.
\end{enumerate}
\end{fact}
\begin{proof}
For (i), see~\cite[Theorem~15.28, $(a)\Leftrightarrow (h)$]{Th2}, for (ii), see~\cite[Theorem~15.28, $(a)\Leftrightarrow (c)$]{Th2}, and for (iii), see~\cite[Proposition~15.38]{Th2}.
\end{proof}

\begin{definition}\label{sp}
If $X$ is a Hilbert space, $0<r<\infty$ and $x_0, x_1 \in X$ with $|x_0-x_1| \leq 2r$, then we denote  by  $\Delta_r(x_0,x_1)$ the intersection of all closed balls with radius $r$ and containing both $x_0$ and $x_1$.
\end{definition}

We will use the following properties of ``strongly convex segments'' $\Delta_r(x_0,x_1)$ (sometimes also termed ``lenses'' or ``spindles'').

First, note the easy fact (which follows e.g. from~\cite[Claim~3.2]{ILI}) that
\begin{equation}\label{kbh}
  \{x_0,x_1\} \subset \partial (\Delta_r(x_0,x_1)).
\end{equation}

\begin{fact}\label{dvsp}
Let $X$ be a Hilbert space, $0< r < \infty$, $x_0,x_1 \in X$, $0<|x_0-x_1| < 2r$, $y_0,y_1 \in
 \Delta_r(x_0,x_1)$ and $y_0 \neq y_1$. Then
 $\Delta_r(y_0,y_1) \subset    \Delta_r(x_0,x_1)$. Moreover, if $\{y_0,y_1\} \cap \{x_0,x_1\} = \emptyset$,
 then $\Delta_r(y_0,y_1) \cap \{x_0,x_1\} = \emptyset$.
\end{fact}
\begin{proof}
The  inclusion  $\Delta_r(y_0,y_1) \subset    \Delta_r(x_0,x_1)$ holds by~\cite[Proposition~16.6]{Th2}.
 To prove the ``moreover part'', suppose to the contrary that  $\{y_0,y_1\} \cap \{x_0,x_1\} = \emptyset$ and $x_0 \in \Delta_r(y_0,y_1)$. Using~\cite[Claim~3.1]{ILI} (where $\Delta_r(a,b)$ is denoted by $D_r[a,b]$) we easily obtain that $\Tan(\Delta_r(y_0,y_1), x_0)$ contains a line. On the other hand,~\cite[Claim~3.2]{ILI} easily implies that $\Tan(\Delta_r(x_0,x_1), x_0)$ (which contains	$\Tan(\Delta_r(y_0,y_1), x_0)$) does not contain a line, a contradiction.
\end{proof}

\begin{fact}\label{koule}
Let $X$ be a Hilbert space, $0< r < \infty$, $x_0,x_1 \in X$, $0<|x_0-x_1| < 2r$ and $t\in (0,1)$. Then
\begin{equation}\label{kovsp}
B\left( (1-t)x_0 + t x_1,\, \frac{t(1-t) |x_0-x_1|^2}{2r}\right) \subset \interior(\Delta_r(x_0,x_1)).
\end{equation}
\end{fact}
\begin{proof}
By~\cite[Proposition~16.8]{Th2}
\[B\left( (1-t)x_0 + t x_1,\, r - \sqrt {r^2- t(1-t)|x_0-x_1|^2}    \right) \subset \Delta_r(x_0,x_1), \]
which implies~\eqref{kovsp}, since
\[r - \sqrt {r^2- t(1-t)|x_0-x_1|^2} = \frac{t(1-t)|x_0-x_1|^2}{r + \sqrt {r^2- t(1-t)|x_0-x_1|^2}} > \frac{t(1-t) |x_0-x_1|^2}{2r}.\qedhere\]
\end{proof}

The following important fact goes back to J.P.~Vial~\cite{V} (who used the term ``weakly convex sets'' for uniformly prox-regular sets in $\R^d$). It follows e.g. from~\cite[Proposition~16.14 and~Theorem~16.15]{Th2}.
\begin{fact}\label{rprsp}
Let $X$ be a Hilbert space, $A\subset X$ a closed set   and  $0<r< \infty$. Then the following statements are equivalent.
\begin{enumerate}[(i)]
\item $A$ is $r$-prox-regular.
\item $A\cap  \Delta_r(x_0,x_1) \neq \{x_0,x_1\}$ whenever $x_0,x_1 \in A$, $|x_0-x_1|<2r$.
\item $A\cap  \Delta_r(x_0,x_1)$ is connected whenever $x_0,x_1 \in A$, $|x_0-x_1|<2r$.
\end{enumerate}
\end{fact}

\section{Uniformly and locally prox-regular sets: relations between them and their stability with respect to unions and intersections}\label{ulpr}

\begin{theorem}\label{prskou}
Let $X$ be a Hilbert space, $C\subset X$ a  closed set which is prox-regular at a point $c\in C$. Then there exists $\rho_0>0$ such that  $C \cap \overline B(c,\rho)$ is $\rho_0$-prox-regular for each  $\rho < \rho_0$.
\end{theorem}
\begin{proof}
By~\cite[Theorem~15.73, $(a) \Leftrightarrow (r)$]{Th2} we can choose a neighbourhood $U$ of $c$ and two real numbers $R>0$ and  $0< \ep \leq 1$ such that for all $x,y \in C \cap U$ and for all $t \in [0,\ep]$
\begin{equation}\label{dczt}
 d_C(z_t) \leq \frac{1}{2R} \min \{t,1-t\} |y-x|^2,
\end{equation}
where  $z_t\eqdef (1-t)x + ty$.

Choose $0<\rho_0< R/4$ such that $\overline B(c,\rho_0) \subset U$, fix an arbitrary $\rho< \rho_0$ and set $A\eqdef C \cap  \overline B(c,\rho)$. To prove that $A$ is $\rho_0$-prox-regular, we will use  condition~(ii) of~Fact~\ref{rprsp}. So choose arbitrary
$x_0,x_1 \in A$ with $|x_0-x_1|<2\rho_0$. Then $\{x_0,x_1\} \subset C\cap U$. Applying~\eqref{dczt} with $x\eqdef x_0$, $y\eqdef x_1$ and $t\eqdef \min\{\ep, 1/2\}$, we obtain that
\begin{equation}\label{bcn}
B\left(z_t, \frac{1}{R} t|x_1-x_0|^2 \right) \cap C \neq \emptyset.
\end{equation}
Since clearly
\[ \frac{1}{R} t|x_1-x_0|^2 \leq  \frac{1}{2\rho_0} t (1-t)|x_1-x_0|^2,\]
Fact~\ref{koule} and~\eqref{bcn} imply that
$\interior(\Delta_{\rho_0}(x_0,x_1))\cap C \neq \emptyset$. Since $x_0,x_1\in \overline{B}(c,\rho)$, we use~\cite[Prop.~16.6~(c)]{Th2} to obtain that $\Delta_{\rho_0}(x_0,x_1) \subset \overline B(c,\rho)$. Hence, $\interior(\Delta_{\rho_0}(x_0,x_1))\cap A\neq\emptyset$, and~\eqref{kbh} yields that $A\cap  \Delta_{\rho_0} (x_0,x_1) \neq \{x_0,x_1\}$. So $A$ is $\rho_0$-prox-regular by Fact~\ref{rprsp}.
\end{proof}

\begin{theorem}\label{feduni}
Let $X$ be a Hilbert space, $0< r<\infty$ and $A, B \subset X$. If $A$, $B$ and $A \cup B$  are $r$-prox-regular, then $A\cap B$ is $r$-prox-regular as well.
\end{theorem}
\begin{proof}
Consider arbitrary  $x_0,x_1 \in A\cap B$ with $0<|x_0-x_1| < 2r$.  By Fact~\ref{rprsp} (i) we can choose  $y_0 \in A$ and $y_1\in B$ with  $y_0, y_1 \in  \Delta_r(x_0,x_1) \setminus \{x_0,x_1\}$.
Applying Fact~\ref{rprsp} (ii) to the set $A \cup B$, we obtain that the set  $S\eqdef (A\cup B)\cap  \Delta_r(y_0,y_1)$ is connected. Since $S$ is the union of two nonempty closed sets  $A\cap  \Delta_r(y_0,y_1)$ and $B\cap  \Delta_r(y_0,y_1)$, these sets intersect; i.e. $(A\cap B)\cap  \Delta_r(y_0,y_1) \neq \emptyset$. Since Fact~\ref{dvsp} yields $\Delta_r(y_0,y_1) \subset  \Delta_r(x_0,x_1)\setminus  \{x_0,x_1\}$, Fact~\ref{rprsp} implies that  the set $A\cap B$ is $r$-prox-regular.
\end{proof}

\begin{corollary}\label{lsjpr}
Let $X$ be a Hilbert space, $A, B$ be closed subsets of $X$ and $x\in A\cap B$. If $A$, $B$ and $A \cup B$  are  prox-regular at $x$, then $A\cap B$ is  prox-regular at $x$ as well.
\end{corollary}

\begin{proof}
By Proposition~\ref{prskou} there exists $\rho>0$ such that the sets $A \cap \overline B(x,\rho)$, $B \cap \overline B(x,\rho)$ and $(A\cup B) \cap \overline B(x,\rho)$ are uniformly prox-regular. So, using Theorem~\ref{feduni}, we obtain that  $A\cap B \cap \overline B(x,\rho)$ is also  uniformly prox-regular. Consequently, $A\cap B$ is  prox-regular at~$x$, since clearly $P_{A\cap B}(y)=P_{A\cap B\cap \overline{B}(x,\rho)}(y)$ for every $y\in B(x, \rho/2)$.
\end{proof}

\begin{proposition}\label{klvz}
Let $X$ be a Hilbert space, $\infty> r>0$ and $A, B \subset X$. If both $A$ and~$B$ are $r$-prox-regular and $\dist(A\setminus B, B\setminus A) \geq 2r$, then $A \cup B$ and $A\cap B$ are $r$-prox-regular as well.
\end{proposition}

\begin{proof}
Consider arbitrary $x_0,x_1 \in A\cup B$ with $0<|x_0-x_1| < 2r$. Since $\dist(A\setminus B, B\setminus A) \geq 2r$, we obtain that either  $x_0,x_1 \in A$ or $x_0,x_1 \in  B$. In the first case, by Fact~\ref{rprsp} (i) we have $(A\cap \Delta_r(x_0,x_1)) \setminus \{x_0,x_1\} \neq \emptyset$. So we obtain $(A\cup B) \cap \Delta_r(x_0,x_1)) \setminus \{x_0,x_1\} \neq \emptyset$ in the first case and similarly also in the second case. Using Fact~\ref{rprsp} (i) and subsequently Theorem~\ref{feduni}, we obtain that $A \cup B$ and  $A\cap B$ are $r$-prox-regular.
\end{proof}
The above proposition is simple but still of some interest since it can occasionally be applied. Its following easy generalization is not so natural.
\begin{proposition}\label{klvz2}
Let $X$ be a Hilbert space, $\infty> r>0$ and  $\{A_{\gamma}\}_{\gamma \in \Gamma}$, $\Gamma \neq \emptyset$, is a system  of $r$-prox-regular sets. Let  $A\eqdef  \bigcup_{\gamma \in \Gamma} A_{\gamma}$ be a closed set and $\dist(A_{\gamma}\setminus A_{\gamma^*}, A_{\gamma^*}\setminus A_{\gamma}) \geq 2r$ for each $\gamma \neq \gamma^*$. Then $A$ is  $r$-prox-regular.
\end{proposition}

\section{A tangential property of uniformly prox-regular sets and their dimensions}\label{tdim}
	
This section is motivated by~\cite[Remark~4.15~(2)]{F} where the following result is stated:
\begin{equation}\label{fner}
\text{If $A\subset \R^d$ has positive reach, $a\in A$, and $\dimtop(\Tan(A,a))=k$, then $\dimtop A\geq k$.}
\end{equation}
	
However, Federer's proof of this result is not complete (see Remark~\ref{federer}). Our completion of his proof  (which works also in the more general context of uniformly prox-regular sets in separable Hilbert spaces) uses a natural application of the theory of topological degree (which is not mentioned in~\cite{F}), namely via the simple Lemma~\ref{L:DegreeAppl} below, whose formulation does not involve the notion of topological degree.
	
Using Federer's sketch and  Lemma~\ref{L:DegreeAppl}, the (weaker) inequality  $\dim_H A\geq k$ follows quite easily. To prove  $\dimtop A\geq k$, we need also the  easy (but nontrivial) fact from Lemma~\ref{L:InjProjekce} bellow (which also is not mentioned in~\cite{F}).
		
The following well-known lemma follows easily from basic properties of topological degree	 $d(f,\Omega,y)$ from~\cite[Theorem~3.1]{D}; we present a proof because of the lack of a reference.
	
\begin{lemma}\label{L:DegreeAppl}
Let $\Omega\subset\R^n$ be open bounded, $f\colon \overline{\Omega} \to \R^n$ be continuous, $\eps > 0$, and let $\|f-\Id\|_{\infty}<\eps/2$, where $\Id$ is the identity mapping on $\overline{\Omega}$. Then $y \in f(\overline{\Omega})$ for each $y\in \Omega$ with  $\dist(y,\partial\Omega)>\eps$.
\end{lemma}

\begin{proof}
Clearly $r\eqdef \dist(y,f(\partial\Omega))>\eps/2$, whence $\norm{f-\Id}_{\infty}<r$. By~(d5) and~(d1) of~\cite[Theorem~3.1]{D}, we have $d(f,y,\Omega)=d(\Id,y,\Omega)=1$, and it follows by~\cite[Theorem~3.1~(d4)]{D} that $y\in f(\overline{\Omega})$.
\end{proof}

\begin{lemma}\label{L:InjProjekce}
Let $X$ be a Hilbert space and $U\subset X$ be a closed affine subspace. Let $A\subset X$ be an $r$-prox-regular set, and $\emptyset\neq Q\subset U\cap U_r(A)$. Denote $\tilde{A}\eqdef p_A(Q)$, $P\eqdef \restr{p_U}{\tilde{A}}$ and $K\eqdef  p_U(\tilde A)$. Then:
\begin{enumerate}[(i)]
\item $P$ is one-to-one and  $P^{-1}(y) = p_{S_y}(y),\ y\in K$, where $S_y\eqdef A\cap (p_U)^{-1}(\{y\})$.
\item Moreover, if $Q$ is compact, then $P$ is a homeomorphism.
\end{enumerate}
\end{lemma}

\begin{proof}
First note that, by the assumptions, $\tilde{A}$ is well defined. To prove (i), consider an arbitrary $x \in \tilde A$, set $y\eqdef  P(x)\in K$, and pick any $u\in Q$ such that $x=P_A(u)$. Observe that $x\in S_y$, and consider an arbitrary $x^*\in S_y\setminus \{x\}$. Then $p_U(x^*)= p_U(x)=y$ and so, since $p_U$ is the orthogonal projection  onto $U$, we have $(x-y)\perp (u-y)$ and $(x^*-y)\perp (u-y)$. Using also $|x^*-u| > |x-u|$, we obtain
\[ |x-y| = \sqrt{ |x-u|^2 - |u-y|^2} < \sqrt{ |x^*-u|^2 - |u-y|^2} = |x^*-y|.\]
Therefore $x=p_{S_y}(y)$ and the validity of (i) follows.

If $Q$ is compact then $\tilde{A}$ is compact as well (as $p_A$ is continuous on $Q$). So, since $P$ is continuous (by Fact~\ref{zaklvl}~(i)) and one-to-one, it is  a homeomorphism (from $\tilde{A}$ onto $K$).
\end{proof}

The following theorem is based on the main idea of Federer's~\cite[Remark~4.15~(2)]{F}. It is interesting mainly in the case $C= \Tan(A,a)$; the opposite case is used only in the proof of~\eqref{dims} in the infinite-dimensional case.

\begin{theorem}\label{T:function}
Let $X$ be a Hilbert space, $0<r<\infty$ and $A\subset X$  an $r$-prox-regular set. Let $a\in A$, and $C\subset\Tan(A,a)$ be a closed convex cone with $1\leq \dim C<\infty$. Denote
\[V \eqdef \lspan C, \quad U\eqdef a+V,\quad    Q(t) \eqdef (a+C)\cap \overline{B}(a,t)\quad \text{for}\quad t>0,\]
and define
\[    \tilde{A}  \eqdef p_A(Q(r/2)), \quad    K \eqdef p_{U}(\tilde{A}).\]
Then the following assertions hold.
\begin{enumerate}[(i)]
  \item $p_U|_{\tilde{A}}\colon \tilde{A} \to K$ is a homeomorphism.
  \item\label{LI:dimA1} For every closed cone $\tilde{C}\subset \interior_{V} C\cup\{0\}$ there exists $\delta>0$ such that
        \[(a+\tilde{C})\cap \overline{B}(a,\delta)\subset K.\]
  \item\label{LI:dimA2} There exists a continuous map $\varphi\colon K\to V^\perp$ with the following properties:\smallskip
\begin{enumerate}[(a)]
  \item $\displaystyle\limsup_{k\to a,\; k\in K} \frac{\abs{\varphi(k)}}{\abs{k-a}^2} \leq \frac{1}{2r}$;\smallskip
  \item for every $k\in K$ we have $k+\varphi (k) = p_{A\cap (k+V^\perp)}(k)\in A$.
\end{enumerate}
\end{enumerate}
\end{theorem}

\begin{proof}
By the assumptions, $\tilde A$ is well defined. Without loss of generality, we can assume $a=0$, so $U=V$ is a finite-dimensional subspace of $X$.

Assertion (i) follows immediately from Lemma~\ref{L:InjProjekce} (used with $Q\eqdef Q(r/2)$).

Ad (ii): Following  the basic strategy of the proof of~\cite[Remark~4.15~(2)]{F}, we define, for every $0<t< r$, the mapping
\begin{equation}\label{E:Def_ft}
  f_t\colon Q(1)\to U, \quad f_t(u)=t^{-1}(p_U\circ p_A)(tu)\quad \text{for }u\in Q(1),
\end{equation}
and aim to prove that
\begin{equation}\label{ftstej}
  \text{the maps $f_t$ uniformly converge to  $\Id$ as $t\to 0_+$,}
\end{equation}
where  $\Id$ is the identity mapping on $Q(1)$.	To see this, observe that for  arbitrary $u\in Q(1)$ and  $0<t< r$  we have
\begin{equation}\label{odhad}
  \begin{aligned}
    \abs{f_t(u)-u} &= t^{-1}\abs{p_U\bigl(p_A(tu)\bigr) - tu} = t^{-1}\abs{p_U\bigl(p_A(tu)\bigr) - p_U(tu)} \\
    &= t^{-1}\abs{p_U\bigl(p_A(tu) - tu \bigr)} \leq t^{-1}\abs{p_A(tu) - tu} = t^{-1}d_A(tu)\Eqdef  g_t(u).
  \end{aligned}
\end{equation}

We know by~\eqref{limd} that
\[\lim_{t\to 0_+} g_t(u)=0\quad \text{for every }u\in Q(1).\]
Further, since for every $t>0$ and $u,v\in Q(1)$,
\[\abs{g_t(u)-g_t(v)}= t^{-1}\abs{d_A(tu)-d_A(tv)}\leq t^{-1}\abs{tu-tv}=\abs{u-v},\]
we see that all the functions $g_t$ are $1$-Lipschitz on $Q(1)$. So $(g_t)_{t\in (0,r)}$ is an equicontinuous system of functions on the compact $Q(1)$, which pointwise converge to $0$ as $t\to 0_+$, and therefore it converges uniformly to $0$ on $Q(1)$ (which immediately follows e.g. from~\cite[Theorem~15, Chapter~7]{K}). So~\eqref{odhad} implies~\eqref{ftstej}.
	
Aiming to apply Lemma~\ref{L:DegreeAppl}, set $\Omega\eqdef\interior_U Q(1)$ and note that the convexity of $Q(1)$ implies $\overline{\Omega}=Q(1)$; of course, we may identify $U$ with $\R^n$ (where $n=\dim U$), for $U$ is a finite-dimensional Hilbert space.

Since the set $S\eqdef \tilde{C}\cap \{x\in U\setsep \abs{x}=1/2\}$ is compact and contained in $\Omega$, we may pick  $\eps\in (0,1)$ such that  $\dist(y, \partial \Omega) > \eps$ for each $y\in S$.  By~\eqref{ftstej} we can choose $\eta\in (0,r/2)$ such that $\|f_t-\Id\|_{\infty}<\eps/2$ for every $t\in(0,\eta]$. Now, considering arbitrary $t\in(0,\eta]$ and $y\in S$, Lemma~\ref{L:DegreeAppl} applied  with	$\Omega$, $\eps$, $y$, and  $f\eqdef  f_t$ reveals that $y \in f_t(\overline \Omega)$, and so
\[S \subset f_t(\overline{\Omega})=f_t(Q(1)) \quad \text{ for every $t\in (0,\eta]$}.\]
Consequently
\[tS \subset tf_t(Q(1)) =  p_U(p_A(Q(t))) \subset p_U(\tilde{A})= K\quad\text{for every }t\in(0,\eta].\]
Since $\tilde{C}$ is a cone and clearly $0\in K$, we conclude that
\[\tilde{C}\cap \overline{B}(0,\eta/2)= \bigcup_{t\in[0,\eta]} tS \subset  K,\]
and so the choice $\delta\eqdef  \eta/2$ proves (ii).

Ad (iii): Denote $P\eqdef  p_U|_{\tilde A}$. By (i), $P^{-1}\colon K \to \tilde A \subset A$ is a homeomorphism. Thus setting  $\vf(k)\eqdef  P^{-1}(k)-k,\  k\in K$, is a continuous mapping, clearly $\vf(k) \in U^{\perp}=V^{\perp}$ and $k+ \vf(k)=  P^{-1}(k) \in A,\ \ k\in K$. By (ii),  $0\in K$ is an accumulation point of $K$.
	
By Fact~\ref{zaklvl} (3) (applied with $b= k+ \vf(k)$) we have
\begin{multline}\label{odhvf}
|\vf(k)| = \dist(k+\vf(k), U) \leq \frac{|k+\vf(k)-a|^2}{2r}\\
 = \frac{|k-a|^2+ |\vf(k)|^2}{2r}
 \leq   \frac{(|k-a|+|\vf(k)|)^2}{2r},\ \ k\in K.
\end{multline}
Since $\vf$ is continuous, there exists  $\Delta>0$ such that $k \in K \cap B(a, \Delta)$ implies $|k-a| + |\vf(k)| \leq r$, and so~\eqref{odhvf} gives that $|\vf(k)| \leq \frac{1}{2}(|k-a| + |\vf(k)|)$, and consequently  $|\vf(k)| \leq |k-a|$. Hence, for each  $k \in K \cap B(a, \Delta)$, we have
\[ |\vf(k)| \leq  \frac{|k-a|^2+|\vf(k)|^2}{2r} \leq  \frac{|k-a|^2}{r},\]
therefore
\[ |\vf(k)| \leq 	\frac{|k-a|^2+ |\vf(k)|^2}{2r} \leq  \frac{|k-a|^2}{2r} +  \frac{|k-a|^4}{2r^3},\]
and (iii) (a) follows.

Finally, since
\[P^{-1}(k)=k+\varphi(k),\quad\text{and}\quad k+V^{\perp} = (p_U)^{-1}(\{k\}), \quad k\in K,\]
assertion (iii) (b) follows from Lemma~\ref{L:InjProjekce}~(i).
\end{proof}

\begin{remark}\label{dimca}
Obviously, Theorem~\ref{T:function} (ii) implies  that   $\interior_U K \neq \emptyset$ and this fact implies (via (i) or (iii)) that $A$ contains a surface of dimension $d\eqdef  \dim C$. Consequently, if $X$ is separable, then  $\dimtop A  \geq \dim C$.
The fact that $\interior_U K \neq \emptyset$ can be proved (slightly) more easily than (ii), but we know of no way without using topological degree.
\end{remark}

\begin{remark}\label{federer}
Federer's~\cite[Remark~4.15~(2)]{F} works with the case $X= \R^d$ and $C=\Tan(A,a)$. In this case the basic fact~\eqref{ftstej} is proved and  then it is stated that this fact implies~\eqref{fner}. In our opinion (cf. Remark~\ref{aprplocha}), Federer had known in fact (in the case $X= \R^d$ and $C=\Tan(A,a)$) the whole Theorem~\ref{T:function}.
\end{remark}
	
\begin{remark}\label{RZ}
Note that Theorem~\ref{T:function} in the case $X=\R^d$, $C=\Tan(A,a)$ and $\dim C =d$ gives~\cite[Lemma~3.5]{RZ1} (and essentially coincides with it).
\end{remark}
	
In the case when $\Tan(A,a)$ is an $n$-dimensional vector space ($n\in \N$), the reformulation of Theorem~\ref{T:function} (with $C= \Tan(A,a)$) asserts that there exists a (special) $n$-dimensional surface $S$ with  $a\in S \in A$:
	
\begin{corollary}\label{vektpr}
Let $X$ be a Hilbert space, $0<r<\infty$ and $A\subset X$  an $r$-prox-regular set. Let $a\in A$, and let $T\eqdef  \Tan(A,a)$ be  a finite-dimensional vector of dimension  $n\in \N$. Then there exists $\delta>0$ and a continuous map $\varphi\colon B\to T^\perp$, where $B\eqdef  (a+T) \cap B(a,\delta)$ such that:
\begin{enumerate}[(i)]
  \item $S\eqdef  \{z+ \vf(z)\setsep  z\in B \} \subset A$.\smallskip
  \item $\displaystyle \limsup_{z\to a,\; z\in B} \frac{\abs{\varphi(z)}}{\abs{z-a}^2} \leq \frac{1}{2r}$.\smallskip
  \item For each $z\in B$,  $ z+ \vf(z)= p_{A \cap (a+T^{\perp})}(z)$ and $|\vf(z)|= \dist(z, A \cap (a+T^{\perp}))$.
\end{enumerate}
\end{corollary}

\begin{proof}
It is sufficient to apply Theorem~\ref{T:function} with $C= \Tan(A,a)$ (assertion (ii) of this theorem with $\tilde C\eqdef  C$).
\end{proof}

\begin{remark}\label{aprplocha}
In the case when $\Tan(A,a)$ is $n$-dimensional ($n\in \N$) but it is not a vector space, we can apply Theorem~\ref{T:function} with  $C= \Tan(A,a)$ and set $K^*\eqdef  \interior_U(K \cap \Tan (A,a))$. Then it is easy to see that assertions (ii)-(iv) of Theorem~\ref{T:function} remain true with $K$ replaced by $K^*$, and the $n$-dimensional surface $S^*\eqdef\{z+ \vf(z)\setsep z\in K^* \}$ is contained in $A$ and provides a very good local (near $a$) approximation of the shifted tangent cone $a+ \Tan(A,a)$.
	
It is not difficult to prove that
\[\liminf_{r\to 0+} \frac{\HH^n(S^* \cap  \overline B(a,r))}{\HH^n(\Tan(A,a) \cap  \overline B(0,r))} \geq 1,\]
where $\HH^n$ is the $n$-dimensional Hausdorff measure.	Therefore, this inequality holds if we replace  $S^*$ by its superset $A$, which  is (in the case $X=\R^d$) the second part of~\cite[Remark~4.15~(2)]{F}. The proof of this part is also sketched only, but it suggests that  Federer supposed that the validity of the finite-dimensional case of  Theorem~\ref{T:function} clearly follows from~\eqref{ftstej}.
\end{remark}
	
Now we can prove~\eqref{dims}.
	
\begin{theorem}\label{dimsep}
Let $A$ be a nonempty uniformly prox-regular subset of a separable Hilbert space $X$. Then
\begin{equation}\label{dims2}
\dimtop A = \dim_H A = s\eqdef \sup \bigl\{\dim(\Tan(A,x))\setsep x \in A\bigr \}.
\end{equation}
\end{theorem}	

\begin{proof}
First recall that  $\dim_H A \geq \dimtop A$ holds for each  $A\subset X$ (see~\eqref{thdim}).
If $s=0$ then for each $x\in A$ we have $\Tan(A,x)= \{0\}$ and consequently $x$ is an isolated
point of $A$ (since  then  $\Nor(A,x)=X$ and Fact~\ref{zaklvl} (ii) gives that $B(x,r)\cap A =\{x\}$), and so $\dimtop A=0$. Moreover, since $X$ is separable, $A$ is countable, so
$\dim_H A = 0$ and~\eqref{dims2} follows. If $s >0$ we apply Remark~\ref{dimca} to each   $x\in A$ with $\dim (\Tan(A,x)) >0 $ and each closed cone $C\subset \Tan(A,x)$ with $1 \leq \dim C <\infty$  and easily obtain $\dimtop A  \geq s$.

So it is sufficient to prove that $\dim_H A  \leq s$ whenever $s\in \N$ (the case $s=0$ was already considered and $s=\infty$ is trivial). We will prove this inequality by the well-known method (cf. the proof of~\cite[Remark~4.15~(3)]{F}); but the case $\dim X = \infty$ is more technical. So suppose $s \in \N$ and choose for each $x\in A$ an $s$-dimensional vector space space $V_x$ such that $\Tan(A,x) \subset V_x \subset X$ and set  $N_x\eqdef  (V_x)^{\perp} \subset \Nor(A,x)$. Now choose a countable dense subset $D$ of $X$ and (by Fact~\ref{theta} (i)) a countable dense subset  $\Ve$ of $\Sp_s(X)$. Denote by  $\Z$  the set of all ($s$-dimensional) affine subspaces of $X$ that are of the form  $Z= d+V$, where $d\in D$ and $V\in \Ve$. We will prove that
\begin{equation}\label{pokra}
  A = \bigcup_{Z \in \Z }  p_A(Z \cap  U_{r/2}(A)).
\end{equation}
To this end, consider an arbitrary $x\in A$. Using Fact~\ref{theta} (ii) we choose $V\in \Ve$ such that $N_x$ is a topological complement of $V$. Then there exists $c>0$ such that
\begin{equation}\label{c}
  |\eta| + |v| \leq c |\eta+ v|\ \ \ \text{whenever}\ \ \  v\in V,\ \eta\in N_x.
\end{equation}
Now choose $d\in D$ such that $|d-x|< r/(2c)$ and write $d-x=v + \eta$ with $v\in V$ and  $\eta\in N_x$. Using~\eqref{c} we  obtain  $|\eta| \leq c |d-x|  < r/2$. Consequently, since $\eta \in \Nor(A,x)$, we obtain $p_A(x+\eta) =x$ by Fact~\ref{zaklvl} (ii). Further, $x+\eta =d-v \in d+V\Eqdef  Z \in \Z$ and thus~\eqref{pokra} easily follows. Using~\eqref{pokra} and the Lipschitzness of $\pi_A$ on $U_{r/2}(A)$ (see Fact~\ref{zaklvl}	(i)), we easily obtain  $\dim_H A  \leq s$.
\end{proof}
		
\subsubsection*{Acknowledgements.} We thank Jan Rataj for several useful conversations on the topic.

\section*{Declaration on the use of AI}
We declare that AI tools were not used in any way to derive the results contained in this paper. To some extent, AI was used to search for relevant references.

\end{document}